\documentclass[11pt,a4paper,reqno]{amsart}

\usepackage[T1]{fontenc}
\usepackage[utf8]{inputenc}
\usepackage[english]{babel}
\usepackage{amsmath,amssymb,amsthm}
\usepackage[margin=25mm]{geometry}
\usepackage{microtype}
\usepackage[unicode,colorlinks=true,allcolors=blue]{hyperref}
\hypersetup{pdftitle={The Colliot-Th\'el\`ene conjecture on the isotropy of quadratic forms}}
\makeatletter
\def\@settitle{\begin{center}\normalfont\large\bfseries\@title\end{center}}
\makeatother
\numberwithin{equation}{section}
\newtheorem{theorem}{Theorem}[section]
\newtheorem{lemma}[theorem]{Lemma}
\newtheorem{proposition}[theorem]{Proposition}
\newtheorem{corollary}[theorem]{Corollary}

\AtBeginDocument{}
\newcommand{\Z}{\mathbb Z}
\newcommand{\PP}{\mathbb P}
\newcommand{\OO}{\mathcal O}
\newcommand{\HH}{\mathbb H}
\newcommand{\mm}{\mathfrak m}
\DeclareMathOperator{\Spec}{Spec}
\DeclareMathOperator{\Proj}{Proj}
\DeclareMathOperator{\Frac}{Frac}
\DeclareMathOperator{\Bl}{Bl}
\DeclareMathOperator{\Max}{Max}
\DeclareMathOperator{\rank}{rank}
\title[The Colliot-Th\'el\`ene conjecture on the isotropy of quadratic forms]
{The Colliot-Th\'el\`ene conjecture on the isotropy of quadratic forms}

\author{Artur Tursunbaev}

\address{St.~Petersburg State University,
Universitetskii pr.~28,
St.~Petersburg 198504, Russia}

\email{\href{mailto:tursunbaev.art@gmail.com}{tursunbaev.art@gmail.com}}



\begin{document}
\begin{abstract}
We prove the Colliot-Th\'el\`ene conjecture:
a nondegenerate quadratic form over a regular semilocal
domain $R$, $2\in R^\times$, that is isotropic over $\Frac R$ is isotropic over $R$.
The arithmetic case relies on Gabber's alteration theorem,
a lemma that lowers the dimensions of the closed fibers while keeping
the degree of the finite generic fiber odd, and the Gille--Neher
theorem on descent of isotropy.
The passage to arbitrary regular semilocal domains
of characteristic zero uses Popescu's local approximation
and semilocal factorization.
In positive characteristic, the result of Panin--Pimenov
and the same descent argument are applied.
Consequences are obtained concerning the representation of units
and preservation of the Witt index. The Knebusch conjecture on the
injectivity of $W(R)\to W(\Frac R)$ is proved.
This injectivity, together with the cancellation theorem, implies
the Grothendieck--Serre conjecture for the groups $\operatorname{SO}(q)$.
\end{abstract}
\maketitle

\section{Introduction}

In his 1979 paper, Colliot-Th\'el\`ene~\cite{CT79} asked
whether a nondegenerate quadratic form that is isotropic
over the fraction field of a regular semilocal domain $R$,
where $2\in R^\times$, is isotropic over the ring itself.
Isotropy over a ring means the existence of
a unimodular isotropic vector.
For the associated projective quadric $Q$, the question takes the form
\[
Q(\Frac R)\ne\varnothing
\quad\Longrightarrow\quad
Q(R)\ne\varnothing.
\]

For forms of rank at most four, the assertion is known
from~\cite[Proposition~4.1]{CT79}; the case of regular local
rings of dimension two was treated by Ojanguren~\cite{Oja82}.
Panin~\cite[Remark~4]{Pan09} proved the assertion for regular semilocal domains containing a field of characteristic zero.
Panin and Pimenov obtained the result for regular
semilocal domains containing a field and having infinite
residue fields~\cite[Theorem~1.1]{PP10}.
Another proof of this semilocal result is given in~\cite{PP16};
it also covers characteristic~$2$
under the assumption that the associated projective quadric is smooth.
When $2\in R^\times$, the assumption that the residue fields
are infinite can be removed for rings containing a field by means of
the Gille--Neher theorem on descent along odd-degree
extensions~\cite[Theorem~2.1]{GN21};
the corresponding argument is used in the proof of
Theorem~\ref{thm:main}.

Panin and Tyurin~\cite[Theorem~3.1]{PT24} proved descent
of the representation of units by nondegenerate Pfister forms
over unramified regular local rings
of mixed characteristic $(0,p)$, $p>2$.
Panin and Gaidai-Turlov~\cite[Corollary~1.3]{PGT26}
proved the conjecture for regular semilocal domains
that are geometrically regular over a discrete valuation
ring in which $2$ is invertible.

All rings are commutative with identity and,
unless otherwise stated, Noetherian.
Quadratic forms are considered on free modules
of finite rank.

\begin{theorem}\label{thm:main}
Let $R$ be a regular semilocal domain, $2\in R^\times$,
$K=\Frac R$, and let $q$ be a nondegenerate quadratic form on $R^n$,
$n\ge1$. If $q_K$ is isotropic, then $q$ is isotropic over $R$.
\end{theorem}

Theorem~\ref{thm:main} implies the injectivity
of the natural homomorphism of Witt rings
\[
W(R)\longrightarrow W(K)
\quad\text{(Corollary~\ref{cor:knebusch}).}
\]
For regular local rings, this assertion is known
as the Knebusch conjecture~\cite[p.~256]{Kn77}.
Together with the cancellation theorem, this injectivity yields
the Grothendieck--Serre conjecture for the groups $\operatorname{SO}(q)$
(Corollary~\ref{cor:orthogonal-gs}).

In characteristic zero, the main theorem reduces
to the following arithmetic case.

\begin{theorem}\label{thm:arithmetic}
Let $R$ be a regular semilocal domain of characteristic zero,
essentially of finite type over $\Z[1/2]$, and let $q$ be a nondegenerate
quadratic form over $R$. If $q_{\Frac R}$ is isotropic,
then $q$ is isotropic over $R$.
\end{theorem}

The geometric part of the proof develops a construction
of Panin and Pimenov~\cite{PP10,PP15} based on intersecting
a blow-up with general hyperplanes.
In Lemma~\ref{lem:moving}, this construction lowers the dimensions
of the closed fibers of a projective local complete intersection
morphism of virtual relative dimension zero
over a semilocal base, while keeping the degree
of the finite generic fiber odd.
In the arithmetic case, Gabber's alteration theorem
provides the initial regular projective scheme with finite
generic fiber of odd degree.
Applying the geometric construction and the Gille--Neher
theorem on descent of isotropy yields
Theorem~\ref{thm:arithmetic}.

The passage to arbitrary regular semilocal domains
of characteristic zero relies on Popescu's local approximation
\cite{Pop19} and Lemma~\ref{lem:onepoint}
on factorization through regular semilocal domains
essentially of finite type over $\Z[1/2]$.
The case of positive characteristic follows
from~\cite[Theorem~1.1]{PP10} and
Lemma~\ref{lem:specialization}.
\section{Reducing the dimensions of closed fibers}

Let $A$ be a semilocal domain, $F=\Frac A$,
$\mm_1,\ldots,\mm_s$ its maximal ideals, and
$k_i=A/\mm_i$. All schemes under consideration are over $\Spec A$.
For a tuple of independent variables
$T=(T_1,\ldots,T_\ell)$, set
\[
A(T)=S^{-1}A[T],
\qquad
S=A[T]\setminus\bigcup_{i=1}^s\mm_iA[T].
\]
The ring $A(T)$ is a semilocal domain with maximal ideals
$\mm_iA(T)$, fraction field $F(T)$, and residue fields $k_i(T)$;
the homomorphism $A\to A(T)$ is flat.
For disjoint tuples of variables $T$ and $U$, we naturally identify
$A(T)(U)$ with $A(T,U)$.

We write $\operatorname{vdim}(Y/A)$ for the virtual relative
dimension of a local complete intersection morphism. In a local
factorization $Y\hookrightarrow M\to\Spec A$ with $M/A$ smooth
of relative dimension $d$ and the immersion regular of codimension $c$,
it equals $d-c$. Flatness of $Y/A$ is not assumed.

\begin{lemma}\label{lem:moving}
Let $X\to\Spec A$ be a smooth projective morphism of constant
relative dimension. Let a projective $A$-scheme $Y$
be equipped with an $A$-morphism $Y\to X$, and suppose that its structure morphism
$Y\to\Spec A$ is a local complete intersection morphism
of virtual relative dimension zero. Suppose that $Y$ has
a finite generic fiber of degree
\[
d=\dim_F H^0(Y_F,\OO_{Y_F}),
\qquad d\equiv1\pmod2.
\]
Then there exist a finite tuple of variables $T$, the ring
$A'=A(T)$, and a projective $A'$-scheme $Y'$ with a morphism
$Y'\to X_{A'}$ such that the following conditions hold:
\begin{itemize}
\item[(a)] $Y'/A'$ is a local complete intersection morphism of virtual
relative dimension zero, and $Y'_{F(T)}$ is finite of odd degree;
\item[(b)] for every $i$, we have
\[
\dim Y'_{k_i(T)}
\le \max\{0,\dim Y_{k_i}-1\};
\]
\item[(c)] if all the fibers $Y_{k_i}$ are zero-dimensional, then $Y'\to\Spec A'$
is finite and \'etale.
\end{itemize}
\end{lemma}

\begin{proof}
A projective embedding $Y\hookrightarrow\PP_A^N$, together with the given
morphism to $X$, defines a closed immersion
\[
Y\hookrightarrow M=X\times_A\PP_A^N.
\]
Increasing $N$, we may assume that $c=\dim(M/A)\ge1$.
This immersion is regular of codimension $c$; denote its ideal sheaf
by $\mathcal I$.

Consider the blow-up $b:B=\Bl_YM\to M$ and its exceptional divisor $E$.
Since the immersion $Y\hookrightarrow M$ is regular,
\begin{equation}\label{eq:exceptional}
E=\Proj_Y\operatorname{Sym}(\mathcal I/\mathcal I^2),
\qquad
\mathcal I\OO_B=\OO_B(-E),
\qquad
\OO_B(-E)|_E=\OO_E(1).
\end{equation}
Locally, choose a regular sequence $u_1,\ldots,u_c$
generating $\mathcal I$.
The chart of the blow-up corresponding to $u_a$ is defined,
in $c-1$ additional variables, by the regular sequence
\[
u_j-u_az_j\quad(j\ne a).
\]
Over the center, this sequence is regular because the sequence
obtained by adjoining $u_a$ is regular and regular sequences
in a local ring are permutable; outside $E$, the morphism $b$ is
an isomorphism.
Thus $b$ is a local complete intersection morphism of virtual
relative dimension zero, and $\operatorname{vdim}(B/A)=c$.

Choose a relatively very ample line bundle $L$ on $M$.
For a sufficiently large even integer $m$, the line bundle
\[
H=b^*L^{\otimes m}\otimes\OO_B(-E)
\]
defines a projective embedding $B\hookrightarrow\PP_A^w$.

Let $T_{\alpha j}$, $1\le\alpha\le c$, $0\le j\le w$, be
independent variables; denote the full tuple by $T$
and set $A'=A(T)$.
Define
\begin{equation}\label{eq:moving-section}
Y'=B_{A'}\cap
\bigcap_{\alpha=1}^c
\left\{\sum_{j=0}^wT_{\alpha j}X_j=0\right\}
\subset\PP_{A'}^w.
\end{equation}
These $c$ equations form a regular sequence
at every point of the intersection.
Indeed, before passing to $A'$, on the chart $X_\nu\ne0$,
each equation, after division by $X_\nu$, has $1$
as the coefficient of its own variable $T_{\alpha\nu}$.
Eliminating these variables successively, we obtain a polynomial ring
over the coordinate ring of the corresponding open subset of $B$.
Regularity of the sequence is preserved under the subsequent localization.
Hence $Y'/A'$ is a local complete intersection morphism
of virtual relative dimension zero.
Composition with $b$ and the projection $M\to X$ gives the required morphism
$Y'\to X_{A'}$.

Write $t_i=\dim Y_{k_i}$; properness and dominance
of $Y/A$ ensure that these fibers are nonempty.
By~\eqref{eq:exceptional},
\[
\dim E_{k_i}=t_i+c-1.
\]
The complement $B_{k_i}\setminus E_{k_i}$ is isomorphic to
$M_{k_i}\setminus Y_{k_i}$, so
\begin{equation}\label{eq:fibre-dimension}
\dim B_{k_i}\le\max\{c,t_i+c-1\}.
\end{equation}
Successive intersection with $c$ general hyperplanes
over $k_i(T)$ and the bound~\eqref{eq:fibre-dimension} give~(b).
The generic fiber $B_F$ has pure dimension $c$,
and $\dim E_F=c-1$.
Thus $Y'_{F(T)}$ is finite and disjoint from $E_{F(T)}$.

To compute the degree, pass to $F'=F(T)$, retaining
the notation $B$, $E$, $Y$, and $H$.
Set
\[
e=c_1(\OO_B(E)),\qquad
\xi=c_1(\OO_E(1)),\qquad
p:E\to Y.
\]
By~\eqref{eq:exceptional} and the projective bundle formula,
\[
e|_E=-\xi,
\qquad
p_*\bigl(\xi^{c-1}\cap[E]\bigr)=[Y].
\]
Since $Y'_{F'}$ is a zero-dimensional intersection cut out
by a regular sequence of $c$ sections of $H$, and $m$ is even, we obtain
\begin{equation}\label{eq:moving-degree}
\deg(Y'_{F'})=\deg\bigl(c_1(H)^c\cap[B]\bigr)
\equiv-\deg\bigl(\xi^{c-1}\cap[E]\bigr)
=-d\equiv1\pmod2.
\end{equation}
This proves~(a).

Return to $Y'/A'$ and suppose that all $t_i=0$.
Then
\[
Y'_{k_i(T)}\cap E_{k_i(T)}=\varnothing
\]
for every $i$.
The scheme $B\setminus E=M\setminus Y$ is smooth over $A$
of relative dimension $c$.
By Bertini's theorem, $Y'_{k_i(T)}$ is smooth of dimension zero,
and the differentials of the equations~\eqref{eq:moving-section}
are linearly independent at all its points.
By the Jacobian criterion, $Y'/A'$ is \'etale along each closed fiber.
The image of the non-\'etale locus is closed in $\Spec A'$
and contains no closed points; hence this locus is empty.
Thus $Y'/A'$ is proper and \'etale, and therefore finite.
This proves~(c).
\end{proof}

\section{Descent of isotropy along odd-degree extensions}

Let $q$ be a nondegenerate quadratic form of rank $r$
over a semilocal ring $A$, $2\in A^\times$, and let
$Q=\{q=0\}\subset\PP_A^{r-1}$ be the associated quadric.
For a semilocal $A$-algebra $D$, the condition
$Q(D)\ne\varnothing$ is equivalent to isotropy of $q_D$.

We shall use the Gille--Neher theorem
\cite[Theorem~2.1]{GN21}: if $D$ is a finite locally
free $A$-algebra of constant odd rank,
either \'etale or generated by one element, then isotropy of
$q_D$ implies isotropy of $q$.

\begin{lemma}\label{lem:specialization}
Let $A$ be a semilocal domain, $2\in A^\times$.
If $Q(A(T))\ne\varnothing$, then $Q(A)\ne\varnothing$.
\end{lemma}

\begin{proof}
In view of the equality $A(T)(U)=A(T,U)$, it suffices to consider
a single variable $T$.

The given point is defined over $A[T,1/g]$ for some $g\in S$.
Let $g_i\in k_i[T]$ be the reduction of $g$.
All $g_i$ are nonzero.
Choose an odd integer $e>\deg g$, and let $d_i$ and $c_i$
be the degree and leading coefficient of $g_i$, respectively.
The polynomials
\[
P_i(T)=1+c_i^{-1}T^{e-d_i}g_i(T)
\]
are monic of degree $e$ and coprime to $g_i$.

By the Chinese remainder theorem, choose a monic polynomial
$P\in A[T]$ of degree $e$ with reductions $P_i$, and set
$D=A[T]/(P)$.
The image of $g$ is invertible in every $D/\mathfrak m_iD$,
hence in $D$.
Thus the homomorphism $A[T]\to D$ extends to
$A[T,1/g]\to D$, giving a point in $Q(D)$.

The algebra $D$ is free over $A$, has odd rank,
and is generated by one element.
By~\cite[Theorem~2.1]{GN21}, we obtain $Q(A)\ne\varnothing$.
\end{proof}

\begin{proposition}\label{prop:multisection}
Let $A$ be a semilocal domain,
$2\in A^\times$, and let $Q/A$ be a quadric of positive relative dimension
associated with a nondegenerate form.
Suppose that there exists a projective $A$-scheme $Y$
with a morphism $Y\to Q$, whose structure morphism is a local complete
intersection morphism of virtual relative dimension zero
and has a finite generic fiber of odd degree.
Then $Q(A)\ne\varnothing$.
\end{proposition}

\begin{proof}
Apply Lemma~\ref{lem:moving} with $X=Q$.
As long as the maximum of the dimensions of the closed fibers is positive,
it strictly decreases. After finitely many applications,
all closed fibers become zero-dimensional. One further application
of the lemma gives a finite \'etale scheme $Z$ over $A(V)$
with a morphism $Z\to Q_{A(V)}$; here $V$ is
the union of all the tuples of variables adjoined.
The rank of $Z/A(V)$ is constant because the base
is integral, and is odd by~\eqref{eq:moving-degree}.
The coordinate algebra $D$ of $Z$ is semilocal, and the given
morphism means that $Q(D)\ne\varnothing$.
Theorem~\cite[2.1]{GN21} gives
$Q(A(V))\ne\varnothing$, and
Lemma~\ref{lem:specialization} gives the required point over $A$.
\end{proof}
\section{The arithmetic case}

\begin{proof}[Proof of Theorem~\ref{thm:arithmetic}]
Put $K=\Frac R$, $r=\rank q$, and
$Q=\{q=0\}\subset\PP_R^{r-1}$.
For $r=1$, the hypothesis cannot hold. For $r=2$, the quadric $Q/R$
is finite and \'etale, and its $K$-point extends to an $R$-point
by the normality of $R$. Henceforth, assume $r\ge3$.

Choose a finitely generated $\Z[1/2]$-subalgebra $C\subset R$
of which $R$ is a localization, and put $U=\Spec C$.
If $\mathfrak p_i$ are the inverse images of the maximal ideals of $R$,
then $R$ is the semilocalization of $C$ at these points.
Shrinking $U$ around these points, we may define on $U$ the coefficients
of $q$ and the inverse of the determinant of the matrix of its polar form.
This gives a nondegenerate form $q_U$ and a smooth projective
quadric $Q_U/U$ whose base change is $Q/R$.

Let $\Gamma\subset Q_U$ be the closure of a chosen point
of $Q(K)$, endowed with the reduced structure. The scheme $\Gamma$
is integral, and $\Gamma\to U$ is projective and birational.
As an integral scheme of characteristic zero, $\Gamma$ is flat
over $\Z[1/2]$.

Apply Gabber's theorem~\cite[Theorem~2.4]{IT14}
to $\Gamma\to\Spec\Z[1/2]$ with $\ell=2$ and the empty set as
the specified closed subset. The base is excellent, regular, and
one-dimensional; the morphism is separated, flat, and of finite type.
We obtain a projective $2'$-alteration
$\widetilde\Gamma\to\Gamma$ with regular source.
Choosing a dominating irreducible component, which is open and closed
in the source, we may assume that $\widetilde\Gamma$ is integral;
the degree of its morphism to $\Gamma$ is odd.

After base change from $U$ to $\Spec R$, we obtain
\[
Y=\widetilde\Gamma\times_U\Spec R\longrightarrow Q.
\]
Since this base change is a localization, $Y$ is an integral
regular projective $R$-scheme with finite generic fiber of odd degree.

It remains to verify the local complete intersection condition.
Choose a projective embedding $Y\hookrightarrow\PP_R^N$.
Together with the morphism $Y\to Q$, it defines a closed immersion
\[
Y\hookrightarrow M=Q\times_R\PP_R^N.
\]
Both schemes are regular, so the immersion $Y\hookrightarrow M$ is regular.
The conormal sheaf is locally free; its rank
is constant on the integral scheme $Y$. On the generic fiber, this
rank is $c=\dim(M/R)$, since $Y_K$ is zero-dimensional
and $M_K$ is smooth of pure dimension $c$.
Thus $Y/R$ is a local complete intersection morphism
of virtual relative dimension zero.
Proposition~\ref{prop:multisection} gives $Q(R)\ne\varnothing$.
\end{proof}
\section{Approximation and semilocal reduction}
\label{sec:semilocal}

Put $B=\Z[1/2]$. We will need the following consequence
of Popescu's local approximation theorem.

\begin{proposition}\label{prop:local-swan}
Let $(R,\mathfrak m)$ be a regular local ring
of characteristic zero, with $2\in R^\times$, and let $E$ be a finitely
presented $B$-algebra. Every $B$-homomorphism $E\to R$
admits a factorization
\[
E\longrightarrow A\longrightarrow R,
\]
where $A$ is a regular local domain essentially of finite
type over $B$, and the homomorphism $A\to R$ is local.
\end{proposition}

\begin{proof}
By~\cite[Theorems~1.3, 3.8]{Pop19}, the ring $R$ is
a filtered inductive limit of regular local rings
essentially of finite type over $\Z$.
Since $E$ is finitely presented over $\Z$, the given
homomorphism factors through one of these rings $A_0$.
The image of $1/2\in E$ makes $A_0$ a $B$-algebra.
Localizing $A_0$ at the inverse image of $\mathfrak m$ gives the required
factorization. The intermediate domain has characteristic zero,
since it maps to $R$.
\end{proof}

We will need the following variant of Jacobian factorization
(cf.~\cite[Proposition~3.4]{Pop19}).

\begin{lemma}\label{lem:jacobian-factorization}
Let $A$ be a Noetherian ring, let $\Lambda$ be an arbitrary,
not necessarily Noetherian $A$-algebra, and let $\pi\in A$ be a non-zero-divisor in both $A$ and $\Lambda$.
Let
\[
H=A[X_1,\ldots,X_l]/I,\qquad I=(f_1,\ldots,f_m),
\]
and suppose that an $A$-algebra homomorphism $H\to\Lambda$ is given. Assume that for some
$0\le c\le\min(l,m)$ the conditions
\begin{equation}\label{eq:jacobian-conditions}
\pi\in\Delta_fH,\qquad
\pi I\subset(f_1,\ldots,f_c)+I^2,
\end{equation}
hold, where $\Delta_f$ is the ideal of $c\times c$ minors of the matrix
$(\partial f_i/\partial X_j)_{i\le c}$.
If there exists an $A$-algebra homomorphism
$H/\pi^4H\to A/\pi^4A$ compatible with the homomorphisms
to $\Lambda/\pi^4\Lambda$, then $H\to\Lambda$ factors
through a smooth $A$-algebra.
\end{lemma}

\begin{proof}
Lifting the images of $X_j$ to $A$ and changing variables, we may assume
that $f_i(0)\in\pi^4A$ and that the image of $X_j$ in $\Lambda$ is
$\pi^4\lambda_j$. Put
$J=(\partial f_i/\partial X_j)(0)_{i\le c}$.
The first condition in~\eqref{eq:jacobian-conditions}, evaluated
at zero, and the adjugate matrix identities give a matrix
$S$ of size $l\times c$ and an element $u\in1+\pi^3A$ such that
\[
JS=\pi uI_c.
\]
For new variables $V=(V_1,\ldots,V_c)$,
$W=(W_1,\ldots,W_l)$, put
\[
\xi=\pi^2SV+\pi^3W.
\]
Taylor's formula gives, for $i\le c$,
\[
f_i(\xi)=\pi^3G_i(V,W),\qquad
G_i\equiv V_i+\sum_jJ_{ij}W_j\pmod\pi.
\]
Define
\[
C_0=A[V,W]/(G_1,\ldots,G_c),\qquad
C=C_0/(f_{c+1}(\xi),\ldots,f_m(\xi)).
\]
The substitutions $X\mapsto\xi$ and
$V\mapsto0$, $W_j\mapsto\pi\lambda_j$
give homomorphisms $H\to C\to\Lambda$.
Indeed, the images of $G_i$ vanish, since they
are annihilated by $\pi^3$, which is a non-zero-divisor in $\Lambda$.

The algebra $H[1/\pi]$ is smooth over $A[1/\pi]$:
locally along $V(I)$, the second condition in~\eqref{eq:jacobian-conditions}
and Nakayama's lemma give $I=(f_1,\ldots,f_c)$ after inverting $\pi$,
while the first condition ensures that the Jacobian matrix has full rank.
Eliminating $W$ after inverting $\pi$, we obtain
$C[1/\pi]\simeq H[1/\pi][V]$.

At points over $V(\pi)$, the matrix $(\partial G_i/\partial V_j)$ is invertible, so $C_0$ is smooth over $A$ at these points. In the corresponding local ring, the element $\pi$ is a non-zero-divisor by
flatness. Let $K$ be the ideal generated by the images of
$f_{c+1}(\xi),\ldots,f_m(\xi)$ in this ring.
We have $K\subset\pi^2C_0$ and, by the second
condition in~\eqref{eq:jacobian-conditions},
\[
\pi K\subset K^2\subset\pi^2K.
\]
Nakayama's lemma gives $\pi K=0$, whence $K=0$.
Thus $C_0\to C$ induces isomorphisms of the corresponding
local rings. Hence $C$ is smooth over $A$ everywhere.
\end{proof}

\begin{lemma}\label{lem:onepoint}
Let $R$ be a regular semilocal domain of characteristic
zero, with $2\in R^\times$, and let a nonzero element $a\in R$
belong to exactly one maximal ideal $\mathfrak m$.
Regard $R$ as a $B[T]$-algebra via $T\mapsto a$.
Let $E$ be a finitely presented $B[T]$-algebra,
let a $B[T]$-homomorphism $E\to R$ be given, and assume that $E[1/T]$ is smooth
over $B[T,T^{-1}]$. Then there exists a factorization
\[
E\longrightarrow S\longrightarrow R
\]
through a regular semilocal domain $S$
essentially of finite type over $B$.
\end{lemma}

\begin{proof}
Choose a presentation $E=B[T,X]/I$.
By~\cite[Lemma~4(1)--(3)]{KPP18}, passage to
$\operatorname{Sym}_E(I/I^2)$ and stabilization of the presentation
give a finitely presented $E$-algebra $E'$ admitting
a retraction onto $E$, together with a presentation $E'=B[T,X']/I'$.
For some $f=(f_1,\ldots,f_c)\subset I'$ and $e\ge1$,
we have
\[
\pi=T^e\in((f):I')\Delta_fE'.
\]
This implies the conditions~\eqref{eq:jacobian-conditions}.
The retraction extends the given homomorphism to $E'\to R$.
Put $N=4e$.

Since $a$ belongs to exactly one maximal ideal
$\mathfrak m$, we have
\[
R/a^NR\simeq R_{\mathfrak m}/a^NR_{\mathfrak m}.
\]
By Proposition~\ref{prop:local-swan}, the homomorphism
$E'\to R_{\mathfrak m}$ factors through a regular
local domain essentially of finite type over $B$.
Choosing a model of finite type, we obtain a domain $C$
of finite type over $B$ and a factorization
\[
E'\longrightarrow C\longrightarrow R_{\mathfrak m}
\]
with $C_{\mathfrak q}$ regular, where $\mathfrak q$ is
the inverse image of $\mathfrak mR_{\mathfrak m}$.
The $B[T]$-algebra structure on $C$ is determined by the image of $T\in E'$;
this image is nonzero.

Choose a presentation
\[
A_0=B[T,X_1,\ldots,X_l]\twoheadrightarrow C,
\qquad J=\ker(A_0\to C),
\]
and denote by $\mathfrak n$ the inverse image of $\mathfrak q$.
Since $(A_0)_{\mathfrak n}$ and $C_{\mathfrak q}$ are regular,
the ideal $J(A_0)_{\mathfrak n}$ is generated by part of a regular
system of parameters of $(A_0)_{\mathfrak n}$.
Choose corresponding elements $h_1,\ldots,h_r\in J$.
For some $g\in A_0\setminus\mathfrak n$, we have
\[
J_g=(h_1,\ldots,h_r),
\qquad
C_g=(A_0)_g/(h_1,\ldots,h_r).
\]

The homomorphism $C\to R_{\mathfrak m}$ extends to $C_g$.
Reduction modulo $a^N$ gives a homomorphism
$C_g\to R/a^NR$.
Lift the images of $X_i$ to elements $x_i\in R$,
keeping $T\mapsto a$. Then
\[
h_j(a,x_1,\ldots,x_l)=a^N\delta_j
\qquad(1\le j\le r)
\]
for some $\delta_j\in R$.

Put
\[
D_0=
A_0[\Delta_1,\ldots,\Delta_r]/
(h_1-T^N\Delta_1,\ldots,h_r-T^N\Delta_r).
\]
The substitutions $T\mapsto a$, $X_i\mapsto x_i$, and
$\Delta_j\mapsto\delta_j$ define a homomorphism $D_0\to R$.
Let $\mathcal P$ be the set of inverse images of the maximal
ideals of $R$ in $D_0$, and let $\mathfrak p_0\in\mathcal P$ be
the inverse image of $\mathfrak m$. Define
\[
D=
\bigl(D_0\setminus\textstyle\bigcup_{\mathfrak p\in\mathcal P}
\mathfrak p\bigr)^{-1}D_0.
\]
The homomorphism $D_0\to R$ extends to $D$.

We verify that $D$ is regular and has no $T$-torsion.
For $\mathfrak p\in\mathcal P\setminus\{\mathfrak p_0\}$,
the element $T$ is invertible, and
\[
(D_0)_T\simeq B[T,T^{-1},X_1,\ldots,X_l].
\]
Hence $(D_0)_{\mathfrak p}$ is regular.

Let $\mathfrak l$ be the inverse image of $\mathfrak p_0$
in $A_0[\Delta_1,\ldots,\Delta_r]$, and put
\[
L=A_0[\Delta_1,\ldots,\Delta_r]_{\mathfrak l},
\qquad
h'_j=h_j-T^N\Delta_j.
\]
By the choice of the lifts $x_i$, the maps to the field $R/\mathfrak m$
coincide, so $\mathfrak l\cap A_0=\mathfrak n$.
The elements $h_1,\ldots,h_r$ form part of a regular system
of parameters of $L$.
Since $N\ge2$ and $T\in\mathfrak lL$, the elements $h'_j$
have the same classes in
$\mathfrak lL/(\mathfrak lL)^2$.
Therefore
\[
(D_0)_{\mathfrak p_0}\simeq L/(h'_1,\ldots,h'_r)
\]
is regular.

The homomorphism $D_0\to R$ induces a homomorphism
$(D_0)_{\mathfrak p_0}\to R_{\mathfrak m}$
sending $T$ to $a\ne0$.
Thus $T$ is nonzero in the regular local domain
$(D_0)_{\mathfrak p_0}$ and is a non-zero-divisor.
Consequently, $D$ is regular and $T$ is a
non-zero-divisor in $D$.

We have $g\notin\mathfrak p_0$ and
$T\notin\mathfrak p$ for every
$\mathfrak p\in\mathcal P\setminus\{\mathfrak p_0\}$.
Hence $(g,T^N)D=D$, and $g$ is invertible in $D/T^ND$.
All the $h_j$ vanish in this ring, so the structure
homomorphism $A_0\to D/T^ND$ factors through $C_g$.
Composition with $E'\to C_g$ gives
\[
\rho:E'/\pi^4E'\longrightarrow D/\pi^4D.
\]
By the choice of the lifts $x_i$, this homomorphism is compatible
with the homomorphisms to $R/a^NR$.

Apply Lemma~\ref{lem:jacobian-factorization}
to the base ring $D$, the algebra $E'\otimes_{B[T]}D$,
and the parameter $\pi=T^e$.
The conditions~\eqref{eq:jacobian-conditions} are preserved under base
change, and $\rho$ gives the required homomorphism
modulo $\pi^4$.
The parameter $\pi$ is a non-zero-divisor in both $D$ and $R$.
We obtain a factorization
\[
E'\otimes_{B[T]}D\longrightarrow F\longrightarrow R
\]
through a smooth finitely presented $D$-algebra $F$.

The algebra $F$ is regular and essentially of finite type over $B$.
Since $R$ is a domain, the homomorphism $F\to R$
factors through one of the regular components $F_0$,
which is a domain.
Semilocalizing $F_0$ at the inverse images of the maximal ideals of $R$,
we obtain the required regular semilocal domain $S$
and a factorization $E\to S\to R$.
\end{proof}

\begin{theorem}\label{thm:semilocal-charzero}
Let $R$ be a regular semilocal domain of characteristic
zero, with $2\in R^\times$, and let $q$ be a nondegenerate quadratic
form over $R$. If $q_{\Frac R}$ is isotropic, then $q$ is isotropic over $R$.
\end{theorem}

\begin{proof}
Write $q(w)=w^{\mathsf t}A_Rw$, where $A_R$ is
an invertible symmetric matrix of size $n$.
Let $A=(A_{ij})$ be a symmetric matrix of size $n$,
where the $A_{ij}$ for $i\le j$ are independent variables,
and let $V=(V_1,\ldots,V_n)^{\mathsf t}$. Put
\[
E=
B[A_{ij}\ (i\le j),V_1,\ldots,V_n,\det(A)^{-1}]
\big/(V^{\mathsf t}AV).
\]
Every vector $0\ne v\in R^n$ with $q(v)=0$ defines
a $B$-homomorphism $E\to R$ by the substitutions
$A\mapsto A_R$ and $V\mapsto v$.

It suffices to obtain, for some such $v$, a factorization
\[
E\longrightarrow S\longrightarrow R
\]
through a regular semilocal domain $S$
essentially of finite type over $B$.
Indeed, the images of $A$ and $V$ define a nondegenerate form
$q_S$ and a vector $V_S$ with $q_S(V_S)=0$.
The vector $V_S$ is nonzero, since its image $v$ is nonzero.
Hence $(q_S)_{\Frac S}$ is isotropic.
By Theorem~\ref{thm:arithmetic}, the form $q_S$ has
a unimodular isotropic vector; its image gives such
a vector over $R$.

We proceed by induction on the number $s$ of maximal ideals of $R$.
If $s=1$, clearing denominators in an isotropic vector
over $\Frac R$ gives $0\ne v\in R^n$ with $q(v)=0$,
and Proposition~\ref{prop:local-swan} gives the required
factorization $E\to S\to R$.

Let $s\ge2$ and
$\Max R=\{\mathfrak m_1,\ldots,\mathfrak m_s\}$.
Put
\[
R'=
\bigl(R\setminus\textstyle\bigcup_{i<s}\mathfrak m_i\bigr)^{-1}R.
\]
By the induction hypothesis, $q_{R'}$ has a unimodular
isotropic vector.
Clearing denominators by a multiplier in
$R\setminus\bigcup_{i<s}\mathfrak m_i$, we obtain
$0\ne v\in R^n$ with $q(v)=0$, unimodular over
$R_{\mathfrak m_i}$ for $i<s$.
If $v$ is unimodular over $R$, the proof is complete.
Otherwise, $v\in\mathfrak m_sR^n$.

By the Chinese remainder theorem, after a change of basis
we may assume that
\[
v\equiv e_1\pmod{\mathfrak m_i}\qquad(i<s).
\]
Then $a=v_1\ne0$ belongs to exactly one maximal
ideal, namely $\mathfrak m_s$.

Regard $E$ as a $B[T]$-algebra via $T\mapsto V_1$,
and $R$ via $T\mapsto a$.
The homomorphism $E\to R$ is compatible with these structures.
After inverting $T$, the equation $V^{\mathsf t}AV=0$
allows us to eliminate $A_{11}$, whose coefficient
is $T^2$.
Thus $E[1/T]$ is a localization of a polynomial
$B[T,T^{-1}]$-algebra and is smooth over $B[T,T^{-1}]$.

Lemma~\ref{lem:onepoint} gives the required factorization
$E\to S\to R$, completing the induction.
\end{proof}
\section{Proof of the main theorem and consequences}

\begin{proof}[Proof of Theorem~\ref{thm:main}]
In characteristic zero, the assertion was established in
Theorem~\ref{thm:semilocal-charzero}.
Let $\operatorname{char}R=p>0$. Then $p\ne2$, and $R$ contains
the field $\mathbb F_p$. For a single independent variable $T$, the ring
$R(T)$ is regular and semilocal, and all its residue fields are of the form
$\kappa(\mm)(T)$ and are infinite. The form $q$ is isotropic over
$K(T)=\Frac R(T)$. By~\cite[Theorem~1.1]{PP10}, it has
a unimodular isotropic vector over $R(T)$.
Lemma~\ref{lem:specialization} gives such a vector over $R$.
\end{proof}

\begin{corollary}\label{cor:units}
Let $R$ satisfy the hypotheses of Theorem~\ref{thm:main},
let $K=\Frac R$, let $q$ be a nondegenerate quadratic form over $R$,
and let $a\in R^\times$. If $a$ is represented by $q_K$,
then $a$ is represented by $q$ over $R$.
\end{corollary}

\begin{proof}
By~\cite[Proposition~1.2(b)]{CT79}, the assertion follows
from Theorem~\ref{thm:main}.
\end{proof}

Let $\HH_R$ denote the hyperbolic plane with the form
$(x,y)\mapsto xy$. For a form over $R$, put
\[
i_R(q)=\max\{h:q\simeq\HH_R^{\perp h}\perp q_0
\text{ for some nondegenerate form }q_0\}.
\]

\begin{corollary}\label{cor:witt}
Under the hypotheses of Theorem~\ref{thm:main}, we have
\[
i_R(q)=i_K(q_K),
\]
where the right-hand side is the usual Witt index over the field $K$.
\end{corollary}

\begin{proof}
Choose a decomposition
\[
q\simeq\HH_R^{\perp h}\perp q_0,
\qquad h=i_R(q).
\]
The maximality of $h$ and Theorem~\ref{thm:main} imply
that $(q_0)_K$ is anisotropic.
Hence $i_K(q_K)=h=i_R(q)$.
\end{proof}

\begin{corollary}[The Knebusch conjecture]\label{cor:knebusch}
Let $R$ be a regular semilocal domain,
$2\in R^\times$, and $K=\Frac R$.
The natural homomorphism of Witt rings
\[
W(R)\longrightarrow W(K)
\]
is injective.
\end{corollary}

\begin{proof}
Represent a class in the kernel by a nondegenerate form $q$.
Then $q_K$ is hyperbolic, and Corollary~\ref{cor:witt}
implies that $q$ is also hyperbolic.
Thus its class in $W(R)$ is zero.
\end{proof}

\begin{corollary}[The orthogonal case of the Grothendieck--Serre conjecture]
\label{cor:orthogonal-gs}
Let $R$ be a regular semilocal domain,
$2\in R^\times$, and $K=\Frac R$.
If nondegenerate quadratic forms $q$ and $q'$ over $R$
are isometric over $K$, then they are isometric over $R$.
In particular, for any nondegenerate quadratic form $q$
of positive rank, the natural map
\[
H^1_{\mathrm{\acute{e}t}}(R,\operatorname{SO}(q))
\longrightarrow
H^1_{\mathrm{\acute{e}t}}(K,\operatorname{SO}(q_K))
\]
has trivial kernel.
\end{corollary}

\begin{proof}
By Corollary~\ref{cor:knebusch}, the forms $q$ and $q'$
have the same class in $W(R)$.
Since they have the same rank, the cancellation theorem
\cite[\S0]{CT79} gives $q\simeq q'$.
The last assertion is equivalent to the preceding statement by~\cite[Proposition~1.2(b)]{CT79}.
\end{proof}

\section{An example of a ramified regular semilocal ring}

The following example satisfies the hypotheses of
Theorem~\ref{thm:arithmetic}, but admits no regular
structure homomorphism from a discrete valuation ring and is therefore
not covered by~\cite[Corollary~1.3]{PGT26}.

Let $p>2$ be a prime, and put
\[
C=\Z_{(p)}[x,y,z]/(xy-p),\qquad
\mm_0=(x,y,z),\qquad \mm_1=(x,y,z-1).
\]
Set
\[
R=(C\setminus(\mm_0\cup\mm_1))^{-1}C.
\]
The ring $C$ is a domain. In each of the two corresponding
local rings of $\Spec\Z_{(p)}[x,y,z]$, the equation $xy-p$
has the nonzero class $-p$ modulo the square of the maximal ideal.
Hence $R_{\mm_0}$ and $R_{\mm_1}$ are regular of dimension three.
Thus $R$ is a regular semilocal domain
essentially of finite type over $\Z[1/2]$.

The ring
\[
R/pR=
\bigl(\mathbb F_p[x,y,z]/(xy)\bigr)_{\mm_0,\mm_1}
\]
is reduced, and its local rings at both closed points
are not domains and hence are not regular.

Suppose that there is a regular homomorphism $V\to R$,
where $V$ is a discrete valuation ring
with uniformizer $\pi$.
Since $p$ is not invertible in $R$, we have
$p=u\pi^e$ with $u\in V^\times$ and $e\ge1$.
The reducedness of $R/pR$ implies $e=1$:
otherwise, the image of $\pi$ in $R/pR$ would be a nonzero nilpotent.
Thus $\pi R=pR$, and the closed fiber is
$\Spec(R/pR)$, contrary to the regularity of $V\to R$.

\end{document}